\documentclass[10pt]{article}

\usepackage[margin=1in]{geometry}
\usepackage{amsmath,amssymb,amsthm,mathtools}
\usepackage{microtype}
\usepackage{booktabs}
\usepackage{array}
\usepackage{enumitem}
\usepackage{tikz}
\usetikzlibrary{arrows.meta,calc,positioning,decorations.pathmorphing}
\usepackage[hidelinks]{hyperref}
\usepackage{comment}
\usepackage[normalem]{ulem}

\newtheorem{theorem}{Theorem}[section]
\newtheorem{lemma}[theorem]{Lemma}
\newtheorem{corollary}[theorem]{Corollary}

\newtheorem{conjecture}[theorem]{Conjecture}
\theoremstyle{definition}
\newtheorem{definition}[theorem]{Definition}
\theoremstyle{remark}

\newcommand{\dist}{\operatorname{dist}}

\newcommand{\ZZ}{\mathbb Z}

\title{Simple cubic graphs without connected $s$-partitions}
\author{János Barát\thanks{Alfr\'ed R\'enyi Institute of Mathematics, Hungary and
University of Pannonia, Department of Mathematics, 8200 Veszprém, Egyetem utca 10., Hungary, E-mail: \url{barat@mik.uni-pannon.hu}}
\and
Zoltán L. Blázsik\thanks{Bolyai Institute, University of Szeged, Aradi v\'ertan\'uk tere 1, 6720
Szeged, Hungary. \\ University of Johannesburg Auckland Park, 2006 South Africa, E-mail: \url{blazsik@server.math.u-szeged.hu}}
\and
Edita Má\v cajová\thanks{Faculty of Mathematics, Physics, and Informatics, Comenius University, Bratislava, Slovakia E-mail: \url{macajova@dcs.fmph.uniba.sk}}
\and
Ján Mazák\thanks{Faculty of Mathematics, Physics, and Informatics, Comenius University, Bratislava, Slovakia E-mail: \url{mazak@dcs.fmph.uniba.sk}}}

\date{}

\begin{document}
\maketitle

\begin{abstract}
For an integer $s\ge 1$, an $s$-partition of a graph is a partition of its edge set into connected subgraphs with exactly $s$ edges. We prove that for every $s\ge 4$ there exists a finite simple cubic $2$-edge-connected graph $G_s$ such that $s\mid |E(G_s)|$ but $G_s$ has no $s$-partition. 
Surprisingly, the case $s=6$ is different from the rest of the cases.
\end{abstract}

\section{Introduction}

Let $G$ be a finite graph. For $s\ge 1$, an \emph{$s$-partition} of $G$ is a partition $E(G)=E(H_1)\,\dot\cup\,\cdots\,\dot\cup\,E(H_m)$ 
where each $H_i$ is connected and $|E(H_i)|=s$ for every $i\in\{1,2, \dots, m\}$. Necessarily $s\mid |E(G)|$. We ask whether this divisibility condition can fail to be sufficient even for simple cubic bridgeless graphs.

This problem is closely related to the notion of an $s$-partition introduced by J\"unger, Reinelt, and Pulleyblank~\cite{JRP}. Their definition permits one final connected part of size between $1$ and $s$; when $s\mid |E(G)|$, their notion is exactly the one used here. In 1957, Kotzig~\cite{Kotzig57} proved that every connected graph with even number of edges has a 2-partition. 
The authors in \cite{JRP}, among other things, proved that every $2$-edge-connected graph has a $3$-partition,
every $3$-edge-connected graph has a $4$-partition and every $4$-edge-connected graph has an $s$-partition for every $s$. Catlin's survey \cite{Catlin} records the following 

\begin{conjecture}[J\"unger--Reinelt--Pulleyblank]\label{conj:3edge}Every $3$-edge-connected graph has an $s$-partition for every positive integer $s$, where the final part is allowed to have between $1$ and $s$ edges.
\end{conjecture}

To the best of our knowledge, Conjecture~\ref{conj:3edge} remains open. 
A related recent result of Klimo\v{s}ov\'a and Thomass\'e~\cite{KT} shows that for every fixed $s$, every $3$-edge-connected graph of sufficiently large minimum degree whose size is divisible by $s$ can in fact be decomposed into paths of length $s$. Thus the low-degree case, and especially the cubic case, is a naturally interesting regime to consider.

Our main result shows that edge-connectivity $2$ is insufficient for every $s\ge 4$.

\begin{theorem}\label{thm:main}
For every integer $s\ge 4$, there exists a finite simple cubic $2$-edge-connected graph $G_s$ such that
$s\mid |E(G_s)|$
but $G_s$ has no $s$-partition.
\end{theorem}

The proof is constructive. For every \(s\geq 5\), the constructions use a common building block consisting of two terminal vertices and two disjoint parts, which will be called branches, placed in parallel between the terminals. For \(s\neq 6\), these blocks are arranged cyclically. Using some arithmetic observations, we prove that an \(s\)-partition exists if and only if there exists a closed directed walk in a corresponding auxiliary directed graph, which will be called the \emph{transfer digraph}. By choosing the parameters of the construction appropriately, we obtain an acyclic transfer digraph and hence a graph with no \(s\)-partition.

The case \(s=4\) can be treated by the same transfer-digraph method, but with a smaller branch based on \(K_4-e\). Its number of edges has the required residue modulo \(4\), and four copies of the resulting block arranged cyclically yield a simple cubic 2-edge-connected graph with no \(4\)-partition.

The value \(s=6\) requires a different global structure. For the common two-branch construction, the transfer arithmetic is forced to have step \(3\) modulo \(6\), and the natural cyclic arrangement is in fact decomposable. Instead, we place the same local block on the edges of a non-bipartite cubic skeleton. 

Our examples necessarily exploit \(2\)-edge cuts. Consequently they do not address Conjecture~1.1; the \(3\)-edge-connected version remains a natural open question.

The paper is organized as follows. We first prove the case $s=4$ in Section~\ref{sec:s4-early}, introducing the notation and transfer method. In Section~\ref{sec:block}, we introduce the main building block of our constructions. In Section~\ref{sec:cyclic}, we describe the cyclic arrangement and establish the arithmetic properties of the corresponding transfer digraph. In Section~\ref{sec:not6}, we prove that the parameters can be chosen so that the cyclic construction has no \(s\)-partition for every \(s\geq 5\) with \(s\neq 6\). 
Finally, in Section~\ref{sec:6}, 
we 
use a different global arrangement based on a non-bipartite cubic skeleton.
We use $\dist_G(u,v)$ for the distance between vertices $u$ and $v$ in $G$.


\section{The case \texorpdfstring{$s=4$}{s = 4}}\label{sec:s4-early}

We first prove the case $s=4$. The graph is small enough to describe
explicitly, and its proof introduces the blocks, ring edges and transfer
digraphs that we shall use for the larger values of $s$.

\begin{figure}[!ht]
\centering
\begin{tikzpicture}[
  every node/.style={font=\small},
  vtx/.style={circle,fill=black,inner sep=1.35pt},
  term/.style={circle,fill=black,inner sep=1.65pt},
  edge/.style={draw=black,line width=.65pt},
  ring/.style={draw=blue!55!black,line width=1.05pt},
  ringlabel/.style={fill=white,inner sep=1pt,font=\scriptsize},
  blocklabel/.style={font=\small},
  branchbox/.style={draw=black!65,dashed,rounded corners=2pt,line width=.6pt}
]

\newcommand{\DrawSFourBlock}[4]{%
  \begin{scope}[shift={#2},rotate=#3,scale=#4]
    \coordinate (#1u) at (-1.25,0);
    \coordinate (#1v) at (1.25,0);
    \coordinate (#1at) at (-.48,.55);
    \coordinate (#1ct) at (0,.95);
    \coordinate (#1dt) at (0,.20);
    \coordinate (#1bt) at (.48,.55);
    \coordinate (#1ab) at (-.48,-.55);
    \coordinate (#1cb) at (0,-.95);
    \coordinate (#1db) at (0,-.20);
    \coordinate (#1bb) at (.48,-.55);
    \draw[edge] (#1u)--(#1at) (#1at)--(#1ct) (#1at)--(#1dt)
      (#1ct)--(#1dt) (#1ct)--(#1bt) (#1dt)--(#1bt) (#1bt)--(#1v);
    \draw[edge] (#1u)--(#1ab) (#1ab)--(#1cb) (#1ab)--(#1db)
      (#1cb)--(#1db) (#1cb)--(#1bb) (#1db)--(#1bb) (#1bb)--(#1v);
    \node[term] at (#1u) {};
    \node[term] at (#1v) {};
    \foreach \p in {#1at,#1ct,#1dt,#1bt,#1ab,#1cb,#1db,#1bb}
      {\node[vtx] at (\p) {};}
  \end{scope}%
}

\DrawSFourBlock{m0}{(0,3.5)}{0}{1.8}
\DrawSFourBlock{m1}{(3.5,0)}{-90}{1}
\DrawSFourBlock{m2}{(0,-2.0)}{180}{1}
\DrawSFourBlock{m3}{(-3.5,0)}{90}{1}
\draw[ring] (m0v)--node[ringlabel,pos=.5,sloped=false,xshift=5mm,yshift=3mm] {$e_1$}(m1u);
\draw[ring] (m1v)--node[ringlabel,pos=.5,sloped=false,xshift=3mm,yshift=-3mm] {$e_2$}(m2u);
\draw[ring] (m2v)--node[ringlabel,pos=.5,sloped=false,xshift=-3mm,yshift=-3mm] {$e_3$}(m3u);
\draw[ring] (m3v)--node[ringlabel,pos=.5,sloped=false,xshift=-5mm,yshift=3mm] {$e_0$}(m0u);

\draw[branchbox] (-3.02,1.55) rectangle (3.02,5.98);
\node[blocklabel] at (0,1.31) {$B$};
\node[blocklabel] at (4.92,0) {$B^1$};
\node[blocklabel] at (0,-3.42) {$B^2$};
\node[blocklabel] at (-4.92,0) {$B^3$};
\node[font=\small] at (0,0) {$G_4=R_4(B)$};
\node[font=\scriptsize,fill=white,inner sep=.5pt] at (3.75,1.52) {$u_1$};
\node[font=\scriptsize,fill=white,inner sep=.5pt] at (3.75,-1.52) {$v_1$};
\node[font=\scriptsize,fill=white,inner sep=.5pt] at (1.52,-2.25) {$u_2$};
\node[font=\scriptsize,fill=white,inner sep=.5pt] at (-1.52,-2.25) {$v_2$};
\node[font=\scriptsize,fill=white,inner sep=.5pt] at (-3.75,-1.52) {$u_3$};
\node[font=\scriptsize,fill=white,inner sep=.5pt] at (-3.75,1.52) {$v_3$};
\node[font=\scriptsize,fill=white,inner sep=.5pt] at (-2.7,3.72) {$u_0$};
\node[font=\scriptsize,fill=white,inner sep=.5pt] at (2.7,3.72) {$v_0$};
\draw[branchbox] (-2.48,3.30) rectangle (2.48,5.48);
\node[anchor=south,font=\small] at (0,5.48) {$Q$};
\end{tikzpicture}
\caption{The graph $G_4=R_4(B)$, with one block $B$ and one branch $Q$ outlined.}
\label{fig:s4-construction}
\end{figure}
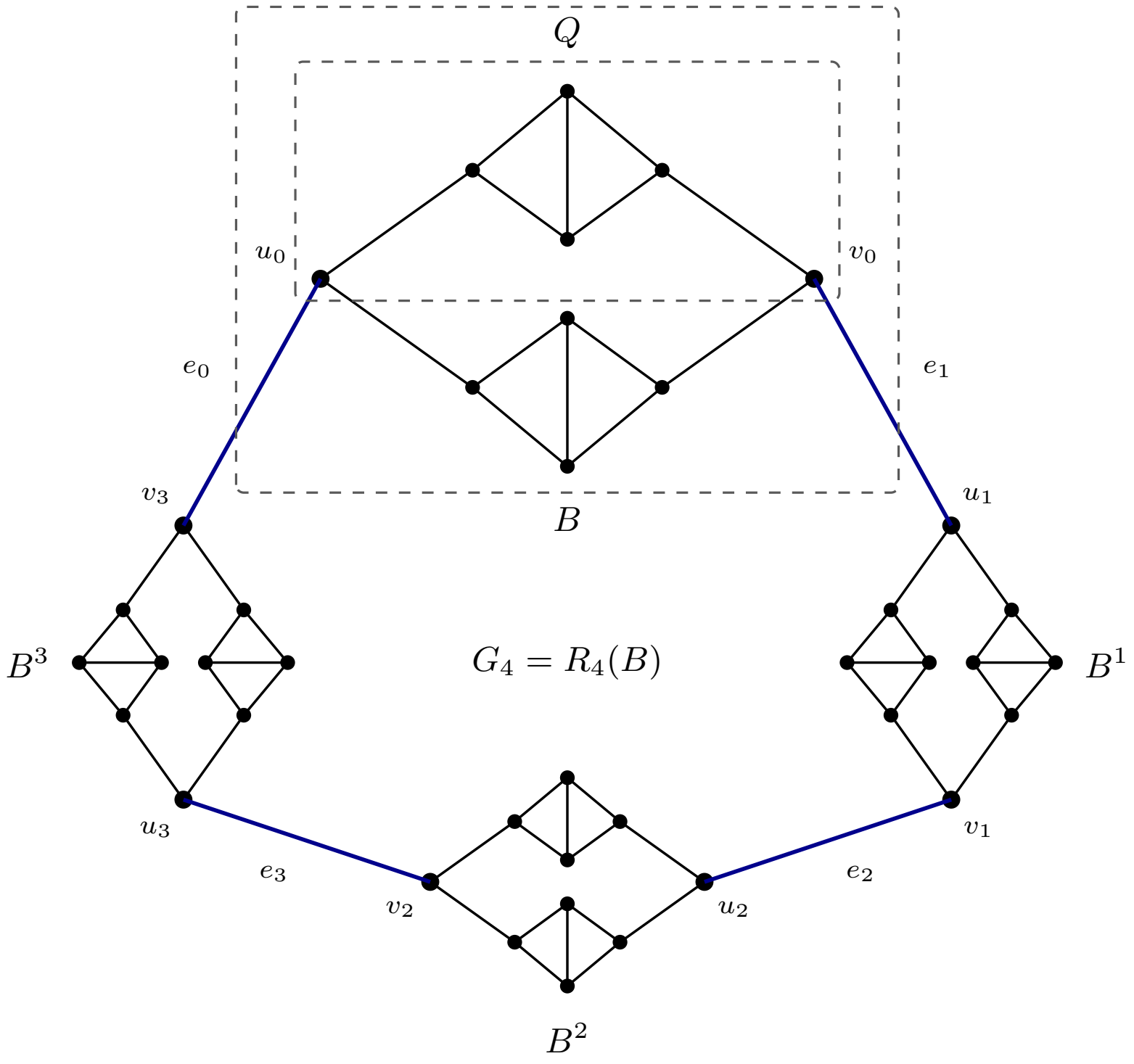

Figure~\ref{fig:s4-construction} illustrates the construction.
Let $Q$ be obtained from $K_4$ by deleting an edge, $ab$ say, adding two new
vertices $u,v$, and adding the edges $ua,bv$. We call $u,v$ its
\emph{terminals}. They have degree one, every other vertex has degree
three, and
$|E(Q)|=7$, $\dist_Q(u,v)=4$.
Take two disjoint copies of $Q$ and identify their left terminals to a
common vertex $u$ and their right terminals to a common vertex $v$.
The resulting graph is a \emph{block} $B$, and its two copies of $Q$ are
its \emph{branches}. The branches meet only at $u,v$, which have degree
two in $B$. Every other vertex has degree three, and
$|E(B)|=14$, $\dist_B(u,v)=4$.

Take four disjoint copies $B^0,\ldots,B^3$ of $B$, with terminals
$u_i,v_i$ in $B^i$, and add the \emph{ring edges} $e_i=v_{i-1}u_i$
for $i=0,1,2,3$, with indices taken modulo $4$. Denote this cyclic arrangement by
$G_4=R_4(B)$. It is $2$-edge-connected and cubic, with $4\cdot14+4=60$ edges.


Suppose that a $4$-partition exists, and let $P_i$ be the piece containing
$e_i$. A connected subgraph containing two ring edges must traverse a
block between them and hence has at least $2+\dist_B(u,v)=6$ edges, so
$P_i\ne P_j$ for $i\ne j$. Apart from $e_i$, the edges of $P_i$ lie in
$B^{i-1}$ and $B^i$, where they form \emph{rooted fragments} at
$v_{i-1}$ and $u_i$, respectively. A rooted fragment at a terminal is a
connected subgraph containing that terminal. A rooted fragment may have
size zero.
Let $k_i$ be the number of edges of $P_i$ in $B^i$. Then
$k_i\in\{0,1,2,3\}$, and $P_i$ has $3-k_i$ edges in $B^{i-1}$, since
$(3-k_i)+1+k_i=4$.
Consequently, inside $B^i$, the pieces $P_i,P_{i+1}$ give rooted fragments
of $k_i$ and $3-k_{i+1}$ edges at $u_i$ and $v_i$, respectively. All
remaining edges of $B^i$ are partitioned into connected four-edge
subgraphs lying entirely inside that block.
The number of remaining edges must therefore be divisible by $4$, which
rules out some pairs $(k_i,k_{i+1})$.

We record the possible local arrangements in the \emph{transfer digraph}
$T_4(B)$.
The vertices of $T_4(B)$ are $0,1,2,3$. There is an arc
$k\to k'$ if $B$ contains edge-disjoint rooted fragments $F_u,F_v$ at
$u,v$ such that
$|E(F_u)|=k$, $|E(F_v)|=3-k'$,
and the remaining edges of $B$ have a $4$-partition. The discussion above
shows that any $4$-partition of $G_4$ gives the closed directed walk
$k_0\longrightarrow k_1\longrightarrow k_2\longrightarrow k_3
\longrightarrow k_0$ in $T_4(B)$. We derive a contradiction by showing that this digraph is acyclic.

If $k\to k'$ is an arc, then after deleting its two fragments the number
of remaining edges is divisible by $4$. Hence
\[
14-k-(3-k')\equiv0\pmod4,
\qquad\text{so}\qquad k'\equiv k+1\pmod4.
\]
Every arc of $T_4(B)$ therefore belongs to the directed cycle
$0\longrightarrow1\longrightarrow2\longrightarrow3\longrightarrow0$.
It suffices to rule out one of these four arcs.

The arc $1\to2$ would require a fragment of one edge at each terminal.
After these two edges are deleted, at most one branch edge survives at
each of $u$, $v$. Since the branches meet only at the terminals, no connected
component of the remainder can contain edges from both branches. Each
remaining four-edge part would therefore lie within one branch.
However, each branch originally has $7$ edges and loses at most two,
leaving $5$, $6$, or $7$ edges. None of these numbers is divisible by $4$.
Thus $1\to2$ is absent, and $T_4(B)$ is acyclic.

\begin{theorem}\label{thm:s4}
The graph $G_4$ is cubic, $2$-edge-connected, has $60$
edges, but admits no $4$-partition.
\end{theorem}


\section{The main building block of our construction} \label{sec:block}

The branch $Q$ used for $s=4$ does not suffice for our construction for general $s$. For $s\ge5$ we use a different family of branches $Q_t$, which does not contain $Q$ as a special case.

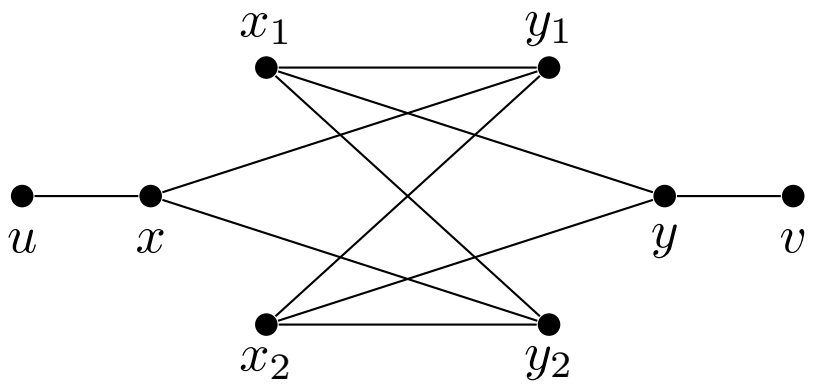
\begin{figure}[ht]
\centering
\begin{tikzpicture}[scale=.85, every node/.style={circle,fill=black,inner sep=1.5pt}]
\node (u) at (-3,0) {};
\node (x) at (-2,0) {};
\node (x1) at (-1.1,1) {};
\node (x2) at (-1.1,-1) {};
\node (y1) at (1.1,1) {};
\node (y2) at (1.1,-1) {};
\node (y) at (2,0) {};
\node (v) at (3,0) {};
\draw (u)--(x) (y)--(v);
\foreach \a in {x,x1,x2}{\foreach \b in {y,y1,y2}{\ifnum\pdfstrcmp{\a}{x}=0\relax\ifnum\pdfstrcmp{\b}{y}=0\relax\else\draw (\a)--(\b);\fi\else\draw (\a)--(\b);\fi}}
\node[fill=none,draw=none,rectangle] at (-3,-.35) {$u$};
\node[fill=none,draw=none,rectangle] at (-2,-.35) {$x$};
\node[fill=none,draw=none,rectangle] at (-1.1,1.3) {$x_1$};
\node[fill=none,draw=none,rectangle] at (-1.1,-1.3) {$x_2$};
\node[fill=none,draw=none,rectangle] at (1.1,1.3) {$y_1$};
\node[fill=none,draw=none,rectangle] at (1.1,-1.3) {$y_2$};
\node[fill=none,draw=none,rectangle] at (2,-.35) {$y$};
\node[fill=none,draw=none,rectangle] at (3,-.35) {$v$};
\end{tikzpicture}
\caption{The base branch $Q_0$ with terminal vertices $u$ and $v$.}
\label{fig:Q0}
\end{figure}

Let $X=\{x,x_1,x_2\}, Y=\{y,y_1,y_2\}$ be the two partite sets of a $K_{3,3}$. Delete the edge $xy$, add two new vertices $u,v$, and add the edges $ux$ and $yv$. Denote the resulting two-terminal graph by $Q_0$, with terminals $u,v$. $Q_0$ is called the \emph{base branch} as illustrated in Figure~\ref{fig:Q0}.

The base branch has $10$ edges, and the distance of the two terminal vertices is $5$ in $Q_0$.
Indeed, the shortest $x$--$y$ path in $K_{3,3}-xy$ has length $3$. The terminals have degree $1$, and every other vertex has degree~$3$.

\begin{figure}[ht]
\centering
\begin{tikzpicture}[every node/.style={circle,fill=black,inner sep=1.5pt}]
\node (a) at (-3,0) {}; \node (b) at (-1.8,0) {}; \draw (a)--(b);
\node[fill=none,draw=none,rectangle] at (-3,-.3) {$a$};\node[fill=none,draw=none,rectangle] at (-1.8,-.3) {$b$};
\node[fill=none,draw=none,rectangle] at (-.7,0) {$\Longrightarrow$};
\node (aa) at (.4,0) {}; \node (p) at (1.2,0) {}; \node (r) at (2,.65) {}; \node (s) at (2,-.65) {}; \node (q) at (2.8,0) {}; \node (bb) at (3.6,0) {};
\draw (aa)--(p) (p)--(r) (p)--(s) (r)--(s) (r)--(q) (s)--(q) (q)--(bb);
\node[fill=none,draw=none,rectangle] at (.4,-.3) {$a$};\node[fill=none,draw=none,rectangle] at (1.2,-.3) {$p$};\node[fill=none,draw=none,rectangle] at (2,.95) {$r$};\node[fill=none,draw=none,rectangle] at (2,-.95) {$s$};\node[fill=none,draw=none,rectangle] at (2.8,-.3) {$q$};\node[fill=none,draw=none,rectangle] at (3.6,-.3) {$b$};
\end{tikzpicture}
\caption{Diamond stretching of an edge $ab$.}
\label{fig:diamond}
\end{figure}
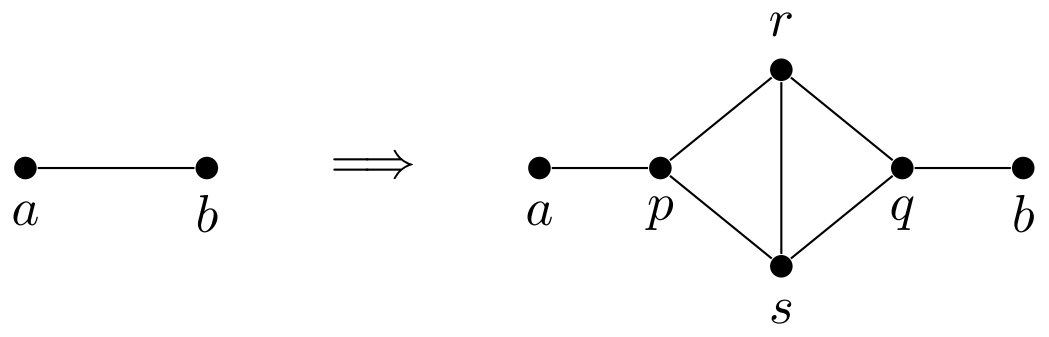

A \emph{diamond} is $K_4-e$, with its two degree-$2$ vertices designated as terminals. Performing a \emph{diamond stretching} on an edge $ab$ means deleting $ab$, taking a new diamond with terminals $p,q$, and adding the edges $ap$ and $qb$; see Figure~\ref{fig:diamond}. The operation adds $6$ edges and $4$ vertices. It replaces a distance-$1$ connection by a distance-$4$ connection between $a,b$.

For $t\ge0$, construct a \emph{branch} $Q_t$ from the base branch $Q_0$ by applying the diamond stretching operation $t$ times successively to the unique edge incident with the left terminal $u$ of $Q_0$. Thus the stretches occur in series near $u$.

\begin{lemma}\label{lem:branch}
For every $t\ge0$, the branch $Q_t$ has degree-$1$ terminals and all other vertices have degree $3$. Moreover,
$M_t:=|E(Q_t)|=10+6t$,
$D_t:=\dist_{Q_t}(u,v)=5+3t$,
$|V(Q_t)|=8+4t$.
\end{lemma}

\begin{proof}
Each diamond stretching operation adds $6$ edges and $4$ vertices to the branch and increases the terminal distance by $3$. Degrees are preserved at the replaced endpoints, the two diamond terminals acquire degree $3$ after attachment, and the terminal $u$ remains of degree $1$.
\end{proof}

\begin{figure}[htbp]
\centering
\begin{tikzpicture}[x=1cm,y=1cm,
  dot/.style={circle,fill=black,inner sep=1.7pt},
  box/.style={draw,rounded corners,minimum width=30mm,minimum height=7mm}]
\node[dot,label=left:$u$] (u) at (0,0) {};
\node[dot,label=right:$v$] (v) at (8,0) {};
\node[box] (q1) at (4,1.15) {$Q_t$};
\node[box] (q2) at (4,-1.15) {$Q_t$};
\draw (u)--(q1)--(v);
\draw (u)--(q2)--(v);
\node[above=2mm of q1,font=\small] {$M_t$ edges, distance $D_t$};
\end{tikzpicture}
\caption{The block $B_t$, consisting of two parallel copies of the universal branch $Q_t$.}
\label{fig:block}
\end{figure}
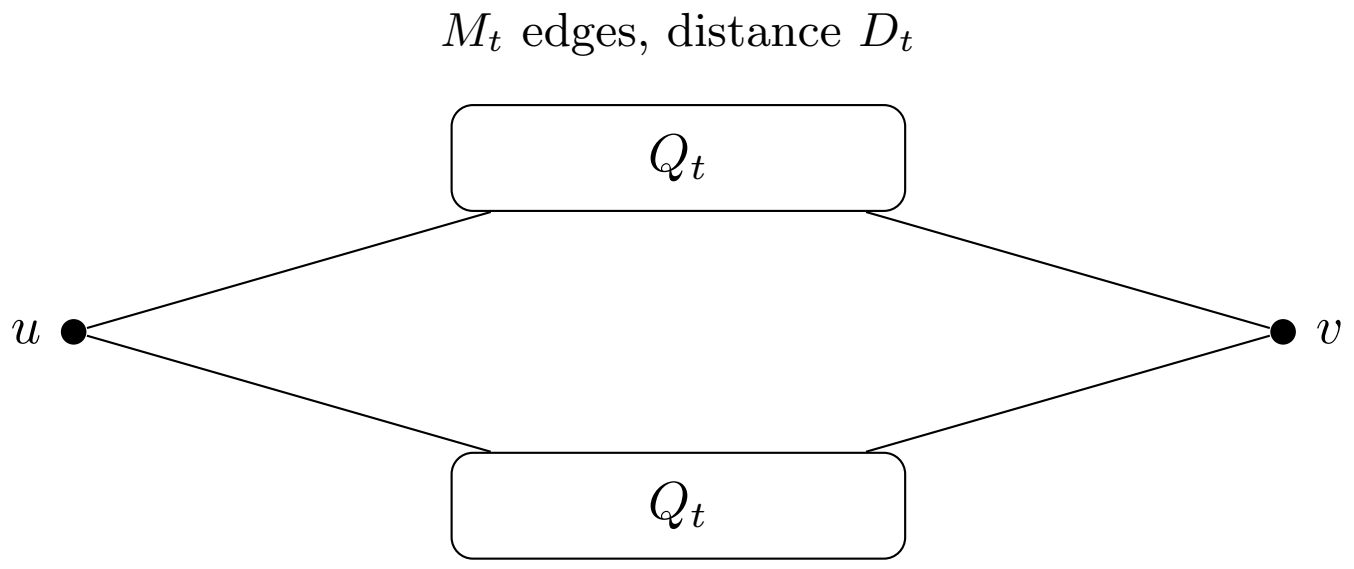

Take two internally vertex-disjoint copies of $Q_t$ and identify their left terminals to a common vertex $u$ and their right terminals to a common vertex $v$. Denote the resulting two-terminal \emph{block} by $B_t$, see Figure~\ref{fig:block}. The two copies of $Q_t$ will be called the \emph{branches} of $B_t$. The terminals $u,v$ have degree $2$, every other vertex has degree $3$, and
$|E(B_t)|=2M_t=20+12t, \dist_{B_t}(u,v)=D_t, |V(B_t)|=14+8t$.

\section{The cyclic arrangement of the blocks} \label{sec:cyclic}

Since we would like to construct 2-edge-connected graphs, which do not admit an $s$-partition, our idea is the following. Arrange the previously introduced blocks cyclically, which give rise to a 2-edge-connected graph and choose the parameters of these blocks so that the $s$-partition is not possible due to some arithmetic obstructions.
Fix $s\ge 5$, and a two-terminal block $B$. Take $s$ disjoint copies of $B$ and denote them by $B^0,\dots,B^{s-1}$, such that $B^i$ has terminals $u_i,v_i$, and add the \emph{ring edges}: $e_i=v_{i-1}u_i$  for every $i\in\{0,1,\dots,s-1\}$ where the indices are counted modulo $s$. Denote the resulting graph by $R_s(B)$.

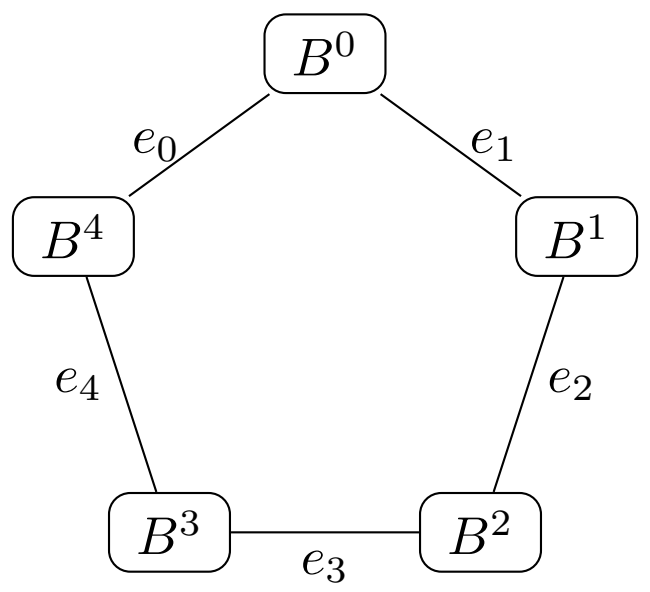
\begin{figure}[ht]
\centering
\begin{tikzpicture}[scale=1]
\foreach \i/\ang in {0/90,1/18,2/-54,3/-126,4/162}{
  \node[draw,rounded corners,minimum width=.8cm,minimum height=.5cm] (B\i) at (\ang:1.75cm) {$B^{\i}$};
}
\draw (B0)--node[right]{$e_1$}(B1);
\draw (B1)--node[right]{$e_2$}(B2);
\draw (B2)--node[below]{$e_3$}(B3);
\draw (B3)--node[left]{$e_4$}(B4);
\draw (B4)--node[left]{$e_0$}(B0);
\end{tikzpicture}
\caption{The schematic figure of $R_s(B)$. Each ring edge joins the right terminal of one block to the left terminal of the next.}
\label{fig:ring}
\end{figure}

If we pick $B=B_t$, then the following is immediate.

\begin{lemma}\label{lem:ringstructure}
The graph $R_s(B_t)$ is simple, cubic, and $2$-edge-connected. Furthermore,
$|E(R_s(B_t))|=s(2M_t+1)=s(21+12t), |V(R_s(B_t))|=s(14+8t)$.
In particular, $s\mid |E(R_s(B_t))|$.
\end{lemma}

\begin{proof}
The graph $R_s(B_t)$ is clearly simple, and since all terminal vertices have $2$ neighbors in their block and one ring edge is incident with them, $R_s(B_t)$ is cubic. The edge and vertex counts are immediate, too.

Every edge that belongs to a $K_{3,3}-e$ or to a diamond lies on a cycle inside its branch element. Every other edge that belongs to a branch $Q_t$ lies on a $u$--$v$ path in that branch and hence on a cycle obtained by returning through the other branch of $B_t$. Finally, a ring edge lies on a cycle formed by all ring edges together with a chosen terminal-to-terminal path in each block. Thus no edge is a bridge, hence $R_s(B_t)$ is $2$-edge-connected.
\end{proof}

Next, we choose the parameter $t$ so that the distance of the two terminals in each block is too large compared to $s$, which implies that in any connected subgraph with exactly $s$ edges there cannot be more than one ring edge.

\begin{lemma}\label{lem:locality} 
If $D_t\ge s-1$,
then every connected subgraph of $R_s(B_t)$ with exactly $s$ edges contains at most one ring edge.
\end{lemma}

\begin{proof}
A connected subgraph containing two distinct ring edges must connect them through one of the two routes around the cyclic arrangement. Either route contains at least one complete terminal-to-terminal traversal of an intervening block. Hence the subgraph contains at least $2+D_t\ge s+1$
edges, a contradiction.
\end{proof}

If we choose $t$ as described in Lemma~\ref{lem:locality}, then in any $s$-partition it should be true that the two ring edges $e_i$ and $e_{i+1}$ incident with the block $B^i$ must belong to connected subgraphs which might use some further edges of $B^i$, but the remaining edges of $B^i$ should have an $s$-partition.

\begin{definition}\label{def:transfer}
Let $B$ be a two-terminal graph with terminals $u,v$. The \emph{transfer digraph} $T_s(B)$ has vertex set $\{0,1,\dots,s-1\}$, and there is an arc $k\to k'$ if there exist edge-disjoint rooted fragments $F_u,F_v\subseteq B$ such that $|E(F_u)|=k$ and $|E(F_v)|=s-1-k'$ holds,
where a non-empty \emph{rooted fragment} is a connected subgraph and it contains the indicated terminal, and such that the remaining edges of $B$ can be partitioned into connected $s$-edge subgraphs. A fragment of size $0$ is interpreted as empty.
\end{definition}

Now we give an equivalent characterization for the existence of an $s$-partition of $R_s(B)$ with respect to the existence of directed walks of length $s$ in $T_s(B)$. 

\begin{lemma}\label{lem:transferexact}
If $D_t\ge s-1$, then $R_s(B_t)$ has an $s$-partition if and only if $T_s(B_t)$ contains a closed directed walk of length $s$.
\end{lemma}


\begin{proof}
Suppose first that $R_s(B_t)$ has an $s$-partition. Let $P_i$ be the unique decomposition member containing ring edge $e_i$. By Lemma~\ref{lem:locality} these $P_i$ members are pairwise distinct. Let $k_i$ denote the number of edges of block $B_t^i$ belonging to $P_i$, the piece entering $B_t^i$ through $u_i$. The piece $P_{i+1}$ must use $s-1-k_{i+1}$ edges of $B_t^i$ at its right terminal because it has $s$ edges all together, and one of the edges is the ring edge $e_{i+1}$. All other edges of $B_t^i$ are covered by decomposition members lying completely inside $B_t^i$. Hence $k_i\longrightarrow k_{i+1}$ is an arc of $T_s(B_t)$. Reading the blocks cyclically gives a closed directed walk of length $s$ in $T_s(B_t)$.

Conversely, suppose $k_0\to k_1\to\cdots\to k_{s-1}\to k_0$ is a closed directed walk in $T_s(B_t)$. In the copy $B_t^i$, choose witnesses $F_u^i,F_v^i$ for the arc $k_i\to k_{i+1}$, together with an $s$-partition of the remaining edges of $B_t^i$. For each $i\in\{0,1,\dots,s-1\}$, consider a connected $s$-edge subgraph $P_i=F_v^{i-1}\cup\{e_i\}\cup F_u^i$.

The $P_i$ subgraphs for $i\in\{0,1,\dots,s-1\}$, together with the chosen decompositions of the remainders of the blocks, partition all edges of $R_s(B_t)$. Thus $R_s(B_t)$ admits an $s$-partition.
\end{proof}

Observe that there is an arithmetic restriction for any arc in $T_s(B)$ since the number of remaining edges for each $B^i$, after deleting the edges of the two rooted fragments, must be divisible by $s$. Again, we state this observation for arbitrary two-terminal graphs.

\begin{lemma}\label{lem:modular}
If a two-terminal graph $B$ has $L$ edges, then every arc $k\to k'$ of $T_s(B)$ satisfies
$k'\equiv k+(s-1-L)\pmod s$.
\end{lemma}

\begin{proof}
For an arc $k\to k'$, the two rooted fragments use $k+(s-1-k')$ edges. The remaining number of edges must be divisible by $s$, so $L-k-(s-1-k')\equiv0\pmod s$,
which is equivalent.
\end{proof}

By Lemma~\ref{lem:modular}, if all the blocks in the cyclic arrangement have the same number of edges, then for any arc $k\to k'$ the difference $k'-k$ should always have the same residue modulo $s$. 
For an integer $q$, let $A(s,q)$ denote the directed graph on $\ZZ/s\ZZ$ with the single outgoing arc $k\longrightarrow k+q$ at every vertex. It is the disjoint union of $\gcd(s,q)$ many directed cycles, each of length $\frac{s}{\gcd(s,q)}$. 
By the previous observation, if the blocks are the same and have $L$ edges, then $T_s(B)$ is a subgraph of $A(s,q)$ for $q=s-1-L$.

\begin{corollary}\label{cor:cyclecriterion}
Assume 
$D_t\ge s-1$ and $T_s(B_t)\subseteq A(s,q)$ for an appropriate $q$. Then $R_s(B_t)$ has an $s$-partition if and only if $T_s(B_t)$ contains a directed cycle.
\end{corollary}

\begin{proof}
A closed directed walk contains a directed cycle, so one direction follows from Lemma~\ref{lem:transferexact}. Conversely, every directed cycle contained in $A(s,q)$ has length $\frac{s}{\gcd(s,q)}$, which divides $s$. Repeating the cycle $\gcd(s,q)$ times gives a closed directed walk of length $s$, and Lemma~\ref{lem:transferexact} applies.
\end{proof}

Thus, within the cyclic framework, acyclicity of the transfer digraph is not merely a convenient sufficient obstruction: it is exactly what is required if we want to prove that an $s$-partition does not exist.



The next elementary observation is the common local obstruction used in every case.

\begin{lemma}\label{lem:branchresidue}
Let $B$ be a block with two $u$--$v$ branches, each with exactly $M$ edges. Let $F_u,F_v\subseteq B$ be edge-disjoint, non-empty connected rooted fragments at $u,v$, respectively. Suppose the remaining edges can be partitioned into connected $s$-edge subgraphs. If $d_i$ is the total number of deleted edges in branch $i$, then
$d_i\equiv M\pmod s\qquad (i=1,2)$.
\end{lemma}

\begin{proof}
Since $F_u$ is non-empty and rooted at $u$, it contains at least one of the two branch edges incident with~$u$; similarly, $F_v$ contains at least one branch edge incident with $v$. Consequently at most one branch edge survives in $B-(E(F_u)\cup E(F_v))$ at each terminal. The two branches meet only at $u,v$, so no connected component of the remainder can contain edges from both branches. Every remaining $s$-edge piece therefore lies entirely within one branch. Hence the number $M-d_i$ of surviving edges in branch $i$ must be divisible by~$s$, proving the claim.
\end{proof}

\begin{corollary}\label{cor:smallfrags}
Assume in Lemma~\ref{lem:branchresidue}, that $M\equiv-h\pmod s$ for some $1\le h<s$. 
If $|E(F_u)|+|E(F_v)|<s-h$, 
then the stated $s$-edge partition of the remainder is impossible.
\end{corollary}

\begin{proof}
We have $0\le d_i\le |E(F_u)|+|E(F_v)|<s-h$, while Lemma~\ref{lem:branchresidue} requires $d_i\equiv s-h\pmod s$, which is impossible.
\end{proof}


Now, we show that $T_s(B_t)$ will be a proper subgraph of $A(s,q)$ without directed cycles if the parameters are chosen appropriately.

\begin{lemma}\label{lem:missing}
Suppose that the number of edges in each branch of the block $B_t$ fulfills
$M_t\equiv-h\pmod s$, for some $1\le h<s$, and put $q=2h-1$.
Then $T_s(B_t)\subseteq A(s,q)$.
More precisely, whenever $1\le k\le s-2h-1$, the arc $k\to k+q$
is absent. In particular, if $s\ge 2h+2$, then
$T_s(B_t)\subsetneq A(s,q)$, and therefore there is no directed cycle in $T_s(B_t)$.
\end{lemma}

\begin{proof}
Since $|E(B_t)|=2M_t$, Lemma~\ref{lem:modular} gives
$k'\equiv k+s-1-2M_t\equiv k+(2h-1)\equiv k+q\pmod s$.
Thus every transfer arc belongs to $A(s,q)$, and hence $T_s(B_t)\subseteq A(s,q)$.

Now let $1\le k\le s-2h-1$ and suppose that $k\to k+q$ were present.
The corresponding rooted fragments have sizes $|E(F_u)|=k$ and $|E(F_v)|=s-1-(k+q)=s-2h-k$.
Therefore both are non-empty, and their total size is $|E(F_u)|+|E(F_v)|=s-2h<s-h$,
contradicting Corollary~\ref{cor:smallfrags}.
Hence every arc $k\to k+q$ with $1\le k\le s-2h-1$ is absent.
In particular, if $s\ge 2h+2$, then the range
$1\le k\le s-2h-1$ is non-empty, so at least one arc of $A(s,q)$ is absent.
Therefore $T_s(B_t)\subsetneq A(s,q)$ and there is no directed cycle in $T_s(B_t)$.
\end{proof}


\section{The cyclic construction except for 6}\label{sec:not6}

Although Lemma~\ref{lem:missing} works for an arbitrary $h$, but it is most powerful for $h=1,2$. 
For a fixed $h$, the parameter $t$ of the universal branch $Q_t$ can be chosen in such a way that the number of edges in $Q_t$ fulfills the required residue condition while simultaneously making its terminal distance arbitrarily large. 

\begin{lemma}\label{lem:param}
For every $s\ge5$ with $s\ne6$, there exist $t\ge0$ and $h\in\{1,2\}$ such that $M_t\equiv-h\pmod s$, and $D_t\ge s-1$ holds simultaneously. 
One may choose $h=1$ for $s=5$, and $h=2$ for $s\ge 7$.
\end{lemma}

\begin{proof}
For $s=5$, the condition $M_t=10+6t\equiv-1\pmod5$ is equivalent to $t\equiv4\pmod5$; for example $t=4$ also satisfies $D_t=5+3t=17\ge 4$.
Now let $s\ge 7$ and set $h=2$. The congruence $M_t\equiv-2\pmod s$ is
$6t\equiv-12\pmod s$.
Since $\gcd(6,s)$ always divides $12$, there is an integer solution. All solutions form a residue class modulo $s/\gcd(6,s)$, so a non-negative solution can be chosen arbitrarily large. We choose one large enough so that $D_t=5+3t\ge s-1$ holds, too.
\end{proof}

Now, we prove the second regime of our main theorem, namely when $s\ge 5$, but $s\ne 6$.

\begin{theorem}\label{thm:cyclic}
For every integer $s\ge5$ with $s\ne6$, there exists a finite simple cubic $2$-edge-connected graph $G_s$ such that $s$ divides $|E(G_s)|$ but $G_s$ has no $s$-partition.
\end{theorem}

\begin{proof}
Choose $t,h$ as in Lemma~\ref{lem:param} and set $G_s=R_s(B_t)$.
By Lemmas~\ref{lem:ringstructure} and~\ref{lem:locality}, the graph is simple, cubic, $2$-edge-connected, satisfies $s\mid|E(G_s)|$, and in any connected subgraph with $s$ edges there is at most one ring edge since $D_t\ge s-1$.

If $s=5$, then $h=1$ and $q=1$. Thus $T_5(B_t)$ is contained in the single directed cycle $A(5,1)$. By Lemma~\ref{lem:missing}, the arc $1\to2$ is absent. Hence $T_5(B_t)$ is acyclic.

Suppose next that $s\ge7$. Then $h=2$ and $q=3$. If $3\nmid s$, the arithmetic digraph $A(s,3)$ is a single directed $s$-cycle. Since $s\ge7$, for $k=1$ the inequality $k\le s-2h-1$ holds. Therefore by Lemma~\ref{lem:missing}, the directed edge $1\to4$ is absent, hence the directed cycle is broken.

Finally suppose $3\mid s$. Since $s\ne6$ and $s\ge7$, necessarily $s\ge9$. The graph $A(s,3)$ is the disjoint union of three directed cycles, corresponding to the three residue classes modulo $3$. The forbidden range in Lemma~\ref{lem:missing} contains $1,2,3$, so the three arcs $1\to4,~2\to5,~3\to6$ are absent. These arcs lie in the three distinct arithmetic directed cycles. Hence all three cycles are broken.

In every case $T_s(B_t)$ is acyclic. Corollary~\ref{cor:cyclecriterion} therefore gives that $G_s$ has no $s$-partition.
\end{proof}

\section{Construction for $s=6$}
\label{sec:6}


Since the cyclic arrangement of our building blocks cannot work for $s=6$, thus we construct a $2$-edge-connected graph that does not admit an $s$-partition using a different structure of the blocks.  

\begin{figure}[ht]
\centering
\begin{tikzpicture}
\node[circle,fill=black,inner sep=1.5pt] (x) at (-3,0) {}; \node[circle,fill=black,inner sep=1.5pt] (y) at (-1.8,0) {}; \draw (x)--(y);
\node at (-3,-.3) {$x$}; \node at (-1.8,-.3) {$y$};
\node at (-.8,0) {$\Longrightarrow$};
\node[circle,fill=black,inner sep=1.5pt] (xx) at (.2,0) {}; \node[draw,rounded corners,minimum width=1.4cm,minimum height=.7cm] (B) at (2,0) {$B_0$}; \node[circle,fill=black,inner sep=1.5pt] (yy) at (3.8,0) {};
\draw (xx)--node[above]{~}(B.west); \draw (B.east)--node[above]{~}(yy);
\node at (.2,-.3) {$x$}; \node at (3.8,-.3) {$y$};
\end{tikzpicture}
\caption{Each edge of the skeleton is replaced by the block $B_0$ together with two attachment edges.}
\label{fig:skeleton}
\end{figure}
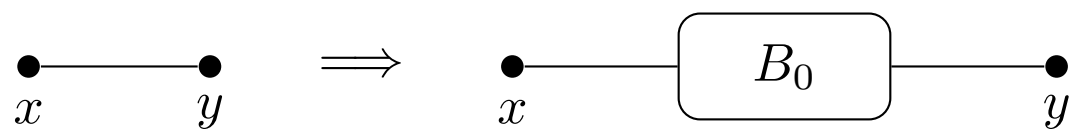

Let $S$ be any finite simple cubic $2$-edge-connected graph, which is called the \emph{skeleton} of the construction. For every edge $e=xy\in E(S)$, take a copy $B_e$ of $B_0$, with terminals $u_e,v_e$, delete the skeleton edge $xy$, and add the two attachment edges $xu_e, v_ey$, see Figure~\ref{fig:skeleton}. 
The orientation of the terminal labels on each skeleton edge is arbitrary. Denote the resulting graph by $G(S)$.

If $S$ has $n$ vertices, then it has $3n/2$ edges and therefore $|V(G(S))|=22n$, and $|E(G(S))|=33n$.
Because $n$ is necessarily even, thus $6$ divides $|E(G(S))|$. The graph $G(S)$ is simple and cubic. It is also $2$-edge-connected: block edges lie on cycles as before, while an attachment edge corresponding to a skeleton edge $e$ lies on a cycle because $e$ lies on a cycle of the bridgeless skeleton.

Any path between two distinct skeleton vertices traverses at least one entire block and two attachment edges, and therefore has length at least $1+D_0+1=7$.
Thus a connected $6$-edge subgraph of $G(S)$ contains at most one skeleton vertex.


Assume that $G(S)$ has a $6$-partition. For a skeleton vertex $x$ and an incident skeleton edge $e$, let $a_{x,e}$ be the number of internal edges of $B_e$ belonging to the decomposition member containing the attachment edge from $x$ to $B_e$. Clearly $0\le a_{x,e}\le5$, 
and these internal edges form a rooted fragment of $B_e$ at the corresponding terminal.

\begin{lemma}\label{lem:boundary}
For every skeleton edge $e=xy$,
\begin{equation}\label{eq:pairs}
(a_{x,e},a_{y,e})\in\{(0,2),(2,0),(3,5),(5,3),(4,4)\}.
\end{equation}
\end{lemma}

\begin{proof}
The decomposition members containing the two attachment edges at $x$ and $y$ are distinct, because a $6$-edge piece cannot contain two skeleton vertices. After their portions in $B_e$ are removed, every remaining edge of $B_e$ is covered by a decomposition member lying entirely inside $B_e$. Hence $20-a_{x,e}-a_{y,e}\equiv0\pmod6$, so $a_{x,e}+a_{y,e}\equiv2\pmod6$.

With both labels between $0$ and $5$, the possible ordered pairs are $(0,2),(1,1),(2,0),(3,5),(4,4),(5,3)$. But the pair $(1,1)$ is impossible by Corollary~\ref{cor:smallfrags}: here $M_0\equiv-2\pmod6$, both rooted fragments are nonempty, and their total size $2$ is smaller than $6-2=4$.
\end{proof}

We now examine one skeleton vertex $x$. The three attachment edges incident with $x$ may belong to one, two, or three decomposition members. Since a $6$-edge member containing $x$ contains no other skeleton vertex, if it contains $r$ attachment edges then $r+\sum a_{x,e}=6$ 
over those $r$ incidences. The value $1$ never occurs by Lemma~\ref{lem:boundary}. Consequently the multiset of the three labels at $x$ must be one of
\begin{equation}\label{eq:types}
A=\{0,0,3\},\qquad B=\{0,4,5\},\qquad C=\{2,2,5\},\qquad D=\{5,5,5\}.
\end{equation}
Indeed, the four possibilities correspond respectively to grouping the three attachment edges as $3$, as $2+1$ in two possible ways, or as $1+1+1$.

\begin{table}[ht]
\centering
\caption{Possible label types at a skeleton vertex.}
\label{tab:types}
\begin{tabular}{cll}
\toprule
Type & label multiset & origin\\
\midrule
$A$ & $\{0,0,3\}$ & all three attachment edges in one $6$-piece\\
$B$ & $\{0,4,5\}$ & two together, one separate\\
$C$ & $\{2,2,5\}$ & two together, one separate\\
$D$ & $\{5,5,5\}$ & three separate $6$-pieces\\
\bottomrule
\end{tabular}
\end{table}

\begin{lemma}\label{lem:bipartite}
If $G(S)$ has a $6$-partition, then $S$ is bipartite.
\end{lemma}

\begin{proof}
Let $n_A,n_B,n_C,n_D$ be the numbers of skeleton vertices of the four types in~\eqref{eq:types}. By~\eqref{eq:pairs}, every label $0$ is paired across a skeleton edge with a label $2$, and conversely. Counting these labels gives
\begin{equation}\label{eq:count1}
2n_A+n_B=2n_C.
\end{equation}
Likewise, every label $3$ is paired with a label $5$, and conversely, so
\begin{equation}\label{eq:count2}
n_A=n_B+n_C+3n_D.
\end{equation}
From~\eqref{eq:count1}, $n_C=n_A+\frac{n_B}{2}$ which can be substituted into~\eqref{eq:count2} and yields $0=\frac32n_B+3n_D$.
Thus $n_B=n_D=0$ and then $n_C=n_A$.

Therefore every skeleton vertex has type $A$ or type $C$. The labels at a type-$A$ vertex are $0$ and $3$, and~\eqref{eq:pairs} pairs these only with $2$ and $5$, which occur at type-$C$ vertices. Hence every skeleton edge joins an $A$-vertex to a $C$-vertex. Hence $S$ is a bipartite graph.
\end{proof}

This implies that if $S$ is not bipartite then the corresponding $G(S)$ does not have a $6$-partition.

\begin{corollary}\label{cor:six}
If $S$ is a finite simple cubic $2$-edge-connected non-bipartite graph, then $G(S)$ is a finite simple cubic $2$-edge-connected graph with $6\mid |E(G(S))|$ and no $6$-partition.
\end{corollary}

Taking $S=K_4$ gives the smallest skeleton for which this construction would work. The resulting graph $G(K_4)$ has
$88$ vertices and $132$ edges. We did not claim that this is the smallest example for $s=6$ that does not admit a $6$-partition.


Now our main result Theorem~\ref{thm:main} follows from the observations above.

\begin{proof}[Proof of Theorem~\ref{thm:main}]
For $s=6$, apply Corollary~\ref{cor:six} with $S=K_4$. For every $s\ge5$ with $s\ne6$, apply Theorem~\ref{thm:cyclic} and for $s=4$, we apply Theorem~\ref{thm:s4}. These constructions cover all integers $s\ge4$.
\end{proof}

\section{Acknowledgements}
The first author was supported by ERC Advanced Grants ``GeoScape'', no.~882971 and \mbox{``ERMiD''}, no.~101054936.
The second author is supported by the National Research, Development and Innovation Fund of the Ministry for Innovation and Technology of Hungary under grant SNN 152582. The third and fourth authors were partially supported by grant No. APVV-23-0076 of the Slovak Research and Development Agency. The third author was additionally partially supported by grant VEGA 1/0173/25, while the fourth author was partially supported by grant VEGA 1/0613/26.

Artificial intelligence (AI) tools were used throughout all stages of manuscript preparation, including literature review, information gathering, data organization, manuscript drafting, language editing, and text refinement. The authors critically reviewed and verified all AI-assisted content, take full responsibility for the accuracy and integrity of the manuscript, and approved the final version for submission.


\begin{thebibliography}{9}

\bibitem{JRP}
M.~J\"unger, G.~Reinelt, and W.~R.~Pulleyblank,
\newblock On partitioning the edges of graphs into connected subgraphs,
\newblock \emph{J. Graph Theory} \textbf{9} (1985), 539--549.
\newblock \href{https://doi.org/10.1002/jgt.3190090416}{doi:10.1002/jgt.3190090416}.

\bibitem{Catlin}
P.~A.~Catlin,
\newblock Supereulerian graphs: A survey,
\newblock \emph{J. Graph Theory} \textbf{16} (1992), 177--196.\\
\newblock \href{https://doi.org/10.1002/jgt.3190160209}{doi:10.1002/jgt.3190160209}.

\bibitem{KT}
T.~Klimo\v{s}ov\'a and S.~Thomass\'e,
\newblock Edge-partitioning $3$-edge-connected graphs into paths,
\newblock \emph{J. Combin. Theory Ser. B} \textbf{156} (2022), 250--293.
\newblock \href{https://doi.org/10.1016/j.jctb.2022.05.001}{doi:10.1016/j.jctb.2022.05.001}.

\bibitem{Kotzig57}
Anton~Kotzig,
\newblock Z teorie kone\v cn\'ych pravideln\'ych grafov tretieho a \v stvrt\'eho stup\v na,
\newblock \emph{\v Casopis pro p\v estov\'an\'i matematiky} \textbf{82} (1957), 76--92.
\newblock \href{https://doi.org/10.21136/CPM.1957.117236}{doi:10.1016/10.21136/CPM.1957.117236}.



\end{thebibliography}
\end{document}